\documentclass[a4paper, 11pt]{amsart}
\usepackage{iftex}
\usepackage{a4wide}
\usepackage[UKenglish]{babel}
\ifPDFTeX 
  \usepackage[utf8]{inputenc}
  \usepackage[T1]{fontenc}
\else 
  \usepackage{fontspec}
\fi
\usepackage{lmodern}
\usepackage{graphicx,subfigure}
\usepackage[colorlinks=true,linkcolor=blue,citecolor=red]{hyperref}
\usepackage{xcolor}
\colorlet{RED}{red}
\usepackage{amssymb, amsfonts, amsmath}
\usepackage[inline]{enumitem}
\usepackage{cases}
\usepackage{lineno}
\usepackage{todonotes}

\usepackage{geometry}
\usepackage{mathtools}
\usepackage{yfonts}
\usepackage[foot]{amsaddr}

\usepackage{geometry}
\usepackage{floatrow}
\usepackage[export]{adjustbox}
\usepackage{comment}
\usepackage{textcomp}
\usepackage{mathrsfs}
\usetikzlibrary{arrows}
\usepackage[ruled,vlined]{algorithm2e}
\usepackage{multirow}
\usepackage{booktabs}
\usepackage{listings}
\usepackage[version=4]{mhchem}
\usepackage{hyperref}
\DeclareCaptionFormat{boldformat}{\textbf{#1#2}#3}

\usepackage{pgfplots}
\pgfplotsset{compat=newest}
\usepackage{tikz}

\newcommand{\R}{\mathbb{R}}

\newcommand{\f}{\mathbf{f}}

\newcommand{\eps}{\varepsilon}

\usepackage{booktabs}
\usepackage{tabularx}

\allowdisplaybreaks

\providecommand{\eps}{\varepsilon}
\providecommand{\R}{\mathbb{R}}
\providecommand{\f}{\mathbf{f}}
\newcommand{\Sph}{\mathbb{S}^{d-1}}
\newcommand{\Q}{\mathcal{Q}}
\newcommand{\E}{\mathcal{E}}
\newcommand{\Max}{\mathcal{M}}
\newcommand{\dd}{\,\mathrm{d}}

\theoremstyle{plain}
\newtheorem{thm}{Theorem}[section]

\newtheorem{prop}[thm]{Proposition} 
\theoremstyle{definition} 
 
\theoremstyle{remark}

\makeatletter
\newcommand\thankssymb[1]{\textsuperscript{\@fnsymbol{#1}}}
\@ifundefined{prop}{\theoremstyle{plain}\newtheorem{prop}{Proposition}[section]}{}
\@ifundefined{lemma}{\theoremstyle{plain}\newtheorem{lemma}{Lemma}}{}
\@ifundefined{remark}{\theoremstyle{remark}\newtheorem{remark}{Remark}}{}
\@ifundefined{hyp}{\theoremstyle{definition}\newtheorem*{hyp}{Assumption (H)}}{}
\makeatother

\author{Tommaso Tenna}
\address[Tommaso Tenna]{Dipartimento di Matematica, Sapienza Università di Roma, P.le Aldo Moro 5, 00185 Rome, Italy -- Université Côte d’Azur, CNRS, LJAD, Parc Valrose, F-06108 Nice, France}
\email[Tommaso Tenna]{tommaso.tenna@uniroma1.it}
\date{}

\begin{document}

\title[Hydrodynamic limit of inelastic mixtures]{On the hydrodynamic limit of the multi-species inelastic Boltzmann equation}

\begin{abstract}
In this paper, we consider the inelastic Boltzmann equation for a mixture of granular gases, in which collisions conserve the mass of each species and the total momentum, but dissipate kinetic energy. We first prove that homogeneous cooling process drives each species towards Dirac masses in velocity sharing a common velocity. In the regime of small Knudsen number, this yields formally a single-velocity pressureless Euler system with drag forces. We then focus on a binary mixture of an inelastic dispersed granular phase and an elastic gas and we formally obtain the pressureless Euler--incompressible Navier--Stokes--Fourier system, under a diffusive scaling with heavy grains.
\end{abstract}

\maketitle

\noindent\textbf{Keywords.} Granular gases; inelastic Boltzmann equation; gas mixtures; hydrodynamic limits; pressureless Euler system; Navier--Stokes equations; two-phase flows.

\smallskip
\noindent\textbf{MSC 2020.} 76T25, 82C40, 35Q20, 35Q35, 76P05.

\section{Introduction}
Granular gases consist of collections of macroscopic particles interacting by energy-dissipating collisions, which we refer to as \textit{inelastic}. In the dilute and rapid flow regime, they are described by Boltzmann-type equations in which the collision operator conserves mass and momentum, but dissipates kinetic energy \cite{brilliantov2004, Carrillo2021}. A more realistic framework consists of granular media composed by particles of different species, for instance characterized by different masses. Such description naturally leads to the multi-species extension of the inelastic Boltzmann equation \cite{reytenna2024}.\\
Consider a granular mixture of $M$ species, each described by a distribution function $f_i(t,x,v)$, depending on time $t\geq 0$, position $x\in\mathbb{T}^d$ and velocity $v\in\R^d$, where we denote by $m_i$ the mass of the particle of species $i$. In absence of external forces, the multi-species Boltzmann-type equation reads as
\begin{equation}
	\label{granular_gases}
	\begin{cases}
		\partial_t f_i + v \cdot \nabla_x f_i = \displaystyle \frac{1}{\eps} \Q_i(\f), \qquad \f=(f_1,\dots,f_M),\\[6pt]
		\Q_i (\f) = \displaystyle \sum_{j=1}^M \Q_{i,j} (f_i,f_j),\\[6pt]
		f_i(0,x, v)= f_{i,0} (x,v),
	\end{cases}
\end{equation}
where $\Q_{i,j}$ is the inelastic collision operator describing the collisions between particles of species $i$ and $j$. The parameter $\eps >0$ is the \textit{Knudsen number}, namely the ratio between the mean free path of particles and the length scale of observation. As $\eps \to 0$, the number of collisions increases and the solution relaxes towards local equilibria of the collision operator.\\
The classical elastic Boltzmann equation has Maxwellian distribution functions as local equilibria of the collision operator and the limit $\eps \to 0$ formally leads to the compressible Euler system \cite{bardos1991, golse2005, Golse2005a, SaintRaymond2009}. The extension to the case of mixtures has been also investigated in different regimes for different collision operators, see \cite{Bisi2011, Bisi2012, Boudin2015, Boudin2017, Bondesan2020, Bisi2021, Puppo2026, Puppo2026a}.\\
The interesting aspect of inelastic collisions is that the dissipation of kinetic energy implies that the only local equilibria are Dirac masses in velocity: all particles at the space coordinate $x$ share the same macroscopic velocity $u(t,x)$. This drastically reduce the complexity of the kinetic equation in the limit $\eps \to 0$, since the solution can be completely described by its local hydrodynamic fields, formally satisfying the pressureless Euler system. The rigorous proof of the limit has been obtained only in the one-dimensional case by Jabin and Rey \cite{Jabin2017}, by using dispersive estimates at the kinetic level. For the sake of completeness, let us mention the series of papers of Alonso, Lods and Tristani, in which the convergence to a modified incompressible Navier-Stokes-Fourier system has been rigorously proved in the \textit{quasi-elastic} regime \cite{alonsolodstristani2020, alonsolodstristani2022} and in the \textit{viscoelastic} regime \cite{alonsolodstristani2025} .\\
For the case of granular mixtures, hydrodynamic equations have been obtained via Chapman-Enskog expansion around the homogeneous cooling state \cite{garzo2002, Garzo2006, garzo2007}, while the analysis of the homogenenous equation has been developed in \cite{reytenna2024}, providing the existence and uniqueness of the solution and characterizing the long-time behavior, i.e. the Haff's cooling law.\\
To the best of our knowledge, the hydrodynamic limits of the multi-species inelastic Boltzmann equation have not been investigated from an analytical point of view.\\
From the modelling point of view, the main goal of this work is providing a kinetic derivation of systems of dispersed particles immersed in a gas, such as sprays, aerosols or fluidised beds. Several kinetic--fluid models have been introduced for the description of such phenomena, such as the Vlasov-Navier-Stokes system proposed in \cite{williams1985, carrillogoudon2006}. The kinetic derivation of these models from a binary mixture has been studied in a series of papers by Bernard, Desvillettes, Golse and Ricci \cite{Bernard2017, Bernard2018, Desvillettes2019} and, in the case of thick sprays with droplets undergoing inelastic collisions, by Desvillettes and Mathiaud \cite{Desvillettes2010}.\\
On the other hand, Choi and coauthors \cite{Choi2016, Choi2021, Choi2023, Choi2024} proposed fluid--fluid models where the dispersed phase is described by the pressureless Euler system coupled with an incompressible (or compressible) Navier-Stokes system through a drift in velocity.\\
The aim of this work is showing that inelastic collisions between particles of the dispersed phase provide a natural mechanism for this closure.

\subsubsection*{Aim of the paper} In this paper we aim to analyze and understand the hydrodynamic limit of Boltzmann-type equations for granular mixtures. We first characterize the states with vanishing energy dissipation, consisting in Dirac masses, and we explicitly compute the momentum and energy exchange between the species for some specific choices of the collision kernels.\\
In the limit of small Knudsen numbers, we formally prove the hydrodynamic limit of a fully inelastic mixture towards a single-velocity pressureless Euler system, as well as a multi-velocity formulation. Furthermore, for a binary mixture of inelastic particles and an elastic gas, we formally obtain a pressureless Euler coupled with the incompressible Navier-Stokes-Fourier system.

\subsubsection*{Structure of the paper} The paper is structured as follows. In 
Section \ref{Section_Multispecies} we recall the microscopic dynamics, the weak form and the main properties of the collision operators. Moreover, we explicitly compute the momentum and energy exchange between species for pseudo-Maxwellian particles. Section \ref{Section_cooling} is devoted to the analysis of the equilibria and to the cooling process. In Section \ref{Section_fully_inelastic}, we consider the hyperbolic limit of a fully inelastic mixture. Section \ref{Section_elastic_inelastic} is focused on the derivation of the hydrodynamic limit for the elastic-inelastic binary mixture.

\section{The Multi-Species Granular Gases Equation}\label{Section_Multispecies}
In this section, we recall the main properties of the collision operators $\Q_{i,j}$ in \eqref{granular_gases}. We will denote \textit{self-collision} operators if $i=j$, describing interactions between particles of the same species, or \textit{cross-collision} operators if $i \neq j$, describing interactions between particles of different species.

\subsection{Microscopic dynamics}
\label{Subsection_Micro_Dynamics}
Collisions preserve the mass of each species and the total momentum, and they dissipate a fraction of kinetic energy according to a \textit{restitution coefficient} $e_{ij}=e_{ji} \in [0,1]$:
    \begin{equation}
    	\label{microscopic_dynamics}
        \begin{cases}
            m_i v' + m_j v'_* = m_i v + m_j v_*,\\[4pt]
            \displaystyle m_i |v'|^2 + m_j |v'_*|^2 - m_i |v|^2 - m_j |v_*|^2 = -\mu_{ij}\frac{1-e_{ij}^2}{2} (1-\langle \nu, \sigma \rangle)|v-v_*|^2 \leq 0,
        \end{cases}
    \end{equation}
    where $\mu_{ij} := m_i m_j /(m_i+m_j)$ is the reduced mass, $\sigma \in \Sph$ and $\nu:= (v-v_*)/|v-v_*|$. The case $e_{ij}=1$ corresponds to the classical elastic collisions, whereas $e_{ij}<1$ corresponds to inelastic collisions. It is possible to consider also a non-constant restitution coefficient, usually depending on the relative velocity $|v-v_*|$ of the colliding particles, but in this work we restrict to the case of constant restitution coefficients.

The conservation of total momentum and the dissipation of energy \eqref{microscopic_dynamics} yield the following parametrizations for the post-collisional velocities $(v', v_*')$ in terms of the pre-collisional ones $(v,v_*)$:
\begin{itemize}
\item The $\omega$-representation
\begin{equation}
\label{omega_representation}
    \begin{aligned}
        v'&=v - \frac{m_j}{m_i+m_j} (1+e_{ij}) ((v-v_*) \cdot \omega)\, \omega,\\
        v_*'&=v_* + \frac{m_i}{m_i+m_j} (1+e_{ij}) ((v-v_*) \cdot \omega)\, \omega,
    \end{aligned}
\end{equation}
where $\omega \in \Sph$.
\item The $\sigma$-representation
\begin{equation}
\label{sigma_representation}
    \begin{aligned}
        v'&=\frac{m_i v+ m_j v_*}{m_i+m_j} + \frac{m_j}{m_i+m_j} \frac{1-e_{ij}}{2} (v-v_*) + \frac{m_j}{m_i+m_j} \frac{1+e_{ij}}{2} |v-v_*| \sigma,\\
        v_*'&=\frac{m_i v+ m_j v_*}{m_i+m_j} - \frac{m_i}{m_i+m_j} \frac{1-e_{ij}}{2} (v-v_*) - \frac{m_i}{m_i+m_j} \frac{1+e_{ij}}{2} |v-v_*| \sigma,
    \end{aligned}
\end{equation}
where $\sigma \in \Sph$ is related to $\omega$ according to
\begin{equation*}
    (g \cdot \omega)\, \omega = \frac{1}{2} ( g- |g| \sigma), \qquad g = v-v_*.
\end{equation*}
\end{itemize}

\subsection{Weak form}
\label{Subsection_Weak_Form}
We assume that the collision kernels have the form \cite{Mischler2006, reytenna2024}
\begin{equation}
	\label{kernel_general}
    B_{ij}(|u|, \cos \theta, \E(\f))=\Phi(|u|) \, b_{ij}(\cos\theta)\, \E(\f)^\gamma,
\end{equation}
where $u=v-v_*$ is the relative velocity, $\theta$ is the angle between $\sigma$ and $u$, $\gamma \geq 0$ and $\E(\f) := \sum_{i=1}^M \int_{\R^d} m_i \frac{|v|^2}{2}\, f_i \dd v $
is the total kinetic energy of the mixture, see \eqref{macro_quantities} below. We consider the \textit{hard-potential} case
\begin{equation}
	\label{generalized_hard_spheres}
	\Phi(|u|) = |u|^\lambda, \quad \lambda \in [0,1], \qquad 0 < \beta_1 \leq b_{ij}(s) \leq \beta_2 < \infty, \quad \forall \, s \in [-1,1].
\end{equation}
In particular, the choice $\lambda=0$ leads to the \textit{pseudo-Maxwellian molecules} case and $\lambda=1$ to the more relevant \textit{hard spheres} case. We will denote by $\tilde{B}_{ij}$ the corresponding collision kernel in the $\omega$-representation.

\subsubsection{Mono-species collision operator}
The operators $\Q_{i,i}$ correspond to the single-species Boltzmann collision operators for granular gases \cite{Mischler2006}, since they describe interactions between particles of the same species. Starting from \eqref{sigma_representation} with $m_i=m_j$, we define the \textit{weak form} in the $\sigma$-representation as follows: for any test function $\psi: \R^d \to \R$,
\begin{equation}
	\label{weak_monospecies_1}
    \int_{\R^d} \Q_{i,i} (f,f) (v) \psi(v) \dd v=\int_{\R^d \times \R^d \times \Sph} f f_* (\psi'-\psi) B_{ii}(|v-v_*|, \cos \theta, \E(\f)) \dd\sigma \dd v \dd v_*,
\end{equation}
where we used the standard notations $f_*=f(v_*)$, $\psi'=\psi(v')$, $\psi'_*=\psi(v'_*)$. If we exchange $(v, v_*,\sigma) \mapsto (v_*, v, -\sigma)$ in \eqref{weak_monospecies_1}, then $v'$ and $v'_*$ are exchanged according to \eqref{sigma_representation}, while $\cos\theta$ is unchanged. Therefore
\begin{equation*}
    \int_{\R^d} \Q_{i,i} (f,f) (v) \psi(v) \dd v=\int_{\R^d \times \R^d \times \Sph} f_* f (\psi'_*-\psi_*) B_{ii}(|v-v_*|, \cos \theta, \E(\f)) \dd\sigma \dd v \dd v_*,
\end{equation*}
which, combined with \eqref{weak_monospecies_1}, gives the analogous weak form
\begin{equation}
	\label{weak_monospecies}
	\begin{aligned}
	\int_{\R^d} \Q_{i,i} (f,f) (v) \psi(v) \dd v &=\frac{1}{2} \int_{\R^d \times \R^d \times \Sph} f_* f (\psi'+\psi'_*-\psi-\psi_*) \\
	&\hspace{3cm} \times B_{ii}(|v-v_*|, \cos \theta, \E(\f)) \dd\sigma \dd v \dd v_*.
	\end{aligned}
\end{equation}
We can derive the weak form in the $\omega$-representation as well, following the same procedure. It reads as \eqref{weak_monospecies_1}--\eqref{weak_monospecies}, where $\dd\sigma$ and $B_{ii}$ are replaced by $\dd\omega$ and $\tilde{B}_{ii}$ and the post-collisional velocities are computed by \eqref{omega_representation}.

\subsubsection{Bi-species collision operator}
In the same spirit, the weak form of the cross-collision operators $\Q_{i,j}$, $i \neq j$, reads as
\begin{equation}
	\label{weak_bispecies}
	\int_{\R^d} \Q_{i,j} (f,g) (v) \psi(v) \dd v= \int_{\R^d \times \R^d \times \Sph} f g_* (\psi'-\psi) B_{ij}(|v-v_*|, \cos \theta, \E(\f)) \dd\sigma \dd v \dd v_*.
\end{equation}
Assuming $B_{ij}=B_{ji}$ and exchanging the roles of $v$ and $v_*$ in the operator $\Q_{j,i}$, we obtain the following characterization
\begin{equation}
	\label{weak_bispecies_sum}
	\begin{aligned}
		\int_{\R^d} \Q_{i,j} (f,g) (v) \psi(v) \dd v &+ \int_{\R^d} \Q_{j,i} (g,f) (v) \phi(v) \dd v \\
		&= \int_{\R^d \times \R^d \times \Sph} f g_* (\psi'+\phi'_*-\psi-\phi_*) \\
		&\hspace{3cm} \times B_{ij}(|v-v_*|, \cos \theta, \E(\f)) \dd\sigma \dd v \dd v_*,
	\end{aligned}
\end{equation}
for any $\psi, \phi: \R^d \to \R$, where $(v',v'_*)$ are given by \eqref{sigma_representation}. Again, the same formulas hold in the $\omega$-representation, replacing $\dd\sigma$ and $B_{ij}$ by $\dd\omega$ and $\tilde B_{ij}$.

\subsection{Macroscopic quantities and conservation properties}
\label{Subsection_conservation}
Let us define the following macroscopic quantities: the number density $n_i$, the mass density $\rho_i$, the mean velocity $u_i$ and the temperature $T_i$ of the species $i$,
\begin{equation}
\label{macro_quantities}
    n_i= \int_{\R^d} f_i \dd v, \quad \rho_i = m_i n_i, \quad n_i u_i = \int_{\R^d} v f_i \dd v, \quad d\, n_i T_i = \int_{\R^d} m_i |v-u_i|^2 f_i \dd v,
\end{equation}
together with the total mass density $\rho = \sum_i \rho_i$, the mean velocity of the mixture $\rho u = \sum_i \rho_i u_i$, and the total kinetic energy
\begin{equation*}
	\E(\f) = \sum_{i=1}^M \int_{\R^d} m_i \frac{|v|^2}{2} f_i \dd v = \sum_{i=1}^M \left( \frac{1}{2}\rho_i |u_i|^2 + \frac{d}{2} n_i T_i \right).
\end{equation*}
As investigated in \cite{reytenna2024}, the key feature of a mixture of granular gases is the dissipation of the total kinetic energy. Indeed, choosing $\psi = 1$ in \eqref{weak_monospecies} and \eqref{weak_bispecies}, and $(\psi, \phi) = (m_i v, m_j v)$ or $(m_i |v|^2/2, m_j|v|^2/2)$ in \eqref{weak_bispecies_sum} together with \eqref{microscopic_dynamics}, we obtain
\begin{equation}
	\label{conservation_mono}
	\int_{\R^d} \Q_{i,i} (f_i,f_i) \begin{pmatrix}
		1 \\ m_i v \\ m_i |v|^2/2
	\end{pmatrix} \dd v =
	\begin{pmatrix}
		0 \\ 0 \\ -\frac12 D_{ii}(f_i,f_i)
	\end{pmatrix},
\end{equation}
and, for $i \neq j$,
\begin{equation}
	\label{conservation_bi}
	\int_{\R^d} \Q_{i,j} (f_i,f_j) \dd v = 0, \qquad \text{and}
\end{equation}
\begin{equation}
	\label{conservation_bi_2}
	\int_{\R^d} \Q_{i,j} (f_i,f_j) \begin{pmatrix}
		m_i \, v \\ m_i |v|^2/2
	\end{pmatrix} \dd v + \int_{\R^d} \Q_{j,i} (f_j,f_i)
	\begin{pmatrix}
		m_j \, v \\ m_j |v|^2/2
	\end{pmatrix} \dd v =
	\begin{pmatrix}
		0 \\ -D_{ij}(f_i,f_j)
	\end{pmatrix}.
\end{equation}
Summing over all the species, we obtain the following relation
\begin{equation}
	\label{conservation_total}
	\sum_{i,j} \int_{\R^d} \Q_{i,j} (f_i,f_j) \begin{pmatrix}
		m_i \, v \\ \displaystyle m_i |v|^2/2
	\end{pmatrix} \dd v =
	\begin{pmatrix}
		0 \\ -\displaystyle\frac{1}{2}\sum_{i,j} D_{ij}(f_i,f_j)
	\end{pmatrix}.
\end{equation}
Here $D_{ij}=D_{ji} \geq 0$ are the energy dissipation functionals, given by
\begin{equation}
	\label{dissipation_functional}
    D_{ij}(f_i,f_j) := \int_{\R^d \times \R^d} f_i\,f_{j*}\, \Delta_{ij} (v-v_*, \E(\f)) \dd v \dd v_*,
\end{equation}
where $\Delta_{ij}$ are the \textit{energy dissipation rates}, computed using the weak formulation and the microscopic dynamics \eqref{microscopic_dynamics}, as in \cite{reytenna2024}
\begin{equation}
	\label{dissipation_rate}
    \Delta_{ij}(u, \E) := \mu_{ij} \frac{1-e_{ij}^2}{2} \int_{\Sph} |u \cdot \omega|^2 \tilde B_{ij}(|u|, \cos \theta, \E) \dd\omega \geq 0,
\end{equation}
where $\mu_{ij}$ is the reduced mass defined in \eqref{microscopic_dynamics}.
Therefore, the conserved quantities are the masses of each species and the total momentum, whereas the total kinetic energy is dissipated.

\subsection{Pseudo-Maxwellian kernels}
\label{Subsection_Maxwell}
For pseudo-Maxwellian kernels, the moments of order one and two of the collision operators can be computed explicitly, since they only depend on the macroscopic quantities \eqref{macro_quantities}, see \cite{Garzo2003}. This property will be crucial in the derivation of the limit systems in Sections \ref{Section_fully_inelastic}-- \ref{Section_elastic_inelastic}. We say that $\tilde B_{ij}$ is an \textit{isotropic pseudo-Maxwellian kernel} if
\begin{equation}
	\label{maxwell_kernel}
	\tilde B_{ij} \equiv \beta_{ij} >0 \quad \text{ is constant}
\end{equation}
and we set
\begin{equation}\label{eq:def_cii}
    c_{ij} := \frac{\beta_{ij}\, |\Sph|}{d}, \quad \kappa_{ij} := c_{ij}\, (1+e_{ij})\, \mu_{ij}.
\end{equation}
We also introduce
\begin{equation}
	\label{notation_a_G}
	a_{ij} := (1+e_{ij}) \frac{m_j}{m_i+m_j}, \qquad G_{ij} := |u_i - u_j|^2 + d\,\frac{T_i}{m_i} + d\,\frac{T_j}{m_j},
\end{equation}
and we observe that $m_i a_{ij} = m_j a_{ji} = (1+e_{ij})\mu_{ij}$, so that $\kappa_{ij} = c_{ij} m_i a_{ij}$.

\begin{lemma}
	\label{lemma_maxwell_moments}
	Let $\tilde B_{ij}$ satisfies \eqref{maxwell_kernel} and let $f_i, f_j \geq 0$ have finite mass and kinetic energy. Then 
	\begin{align}
		\int_{\R^d} \Q_{i,j}(f_i,f_j)\, m_i v \dd v &= \kappa_{ij}\, n_i n_j\, (u_j - u_i), \label{maxwell_momentum}\\
		\int_{\R^d} \Q_{i,j}(f_i,f_j)\, m_i \frac{|v|^2}{2} \dd v &= \kappa_{ij}\, n_i n_j\, (u_j - u_i)\cdot u_i + \Theta_{ij}, \label{maxwell_energy}
	\end{align}
	where the thermal exchange $\Theta_{ij}$ is given by
	\begin{equation}
		\label{thermal_exchange}
		\Theta_{ij} := \int_{\R^d} \Q_{i,j}(f_i,f_j)\, m_i \frac{|v-u_i|^2}{2} \dd v = c_{ij}\, a_{ij}\, n_i n_j \left( \frac{m_i a_{ij}}{2} G_{ij} - d\, T_i \right).
	\end{equation}
	In particular, for the self-collision operators,
	\begin{equation}
		\label{maxwell_self}
		\int_{\R^d} \Q_{i,i}(f_i,f_i)\, m_i \frac{|v|^2}{2} \dd v = - \frac{d}{4}\, c_{ii} \left(1-e_{ii}^2\right) n_i^2\, T_i .
	\end{equation}
	Moreover, for $i\neq j$, the dissipation functional reads $D_{ij}(f_i,f_j) = \frac{1-e_{ij}^2}{2}\, c_{ij}\, \mu_{ij}\, n_i n_j\, G_{ij}$.
\end{lemma}

\begin{proof}
	In the $\omega$-representation, the post-collisional velocity of the particle of species $i$ is $v' = v + a_{ij}\,(g\cdot\omega)\,\omega$, with $g = v_* - v$. Since $$\int_{\Sph} (x\cdot \omega)(y \cdot \omega)\dd\omega = \frac{|\Sph|}{d}\, x \cdot y$$ for any $x,y \in \R^d$, we have
	\begin{equation*}
		\int_{\Sph} (v'-v)\, \beta_{ij} \dd\omega = c_{ij}\, a_{ij}\, g, \qquad \int_{\Sph} \frac{|v'|^2-|v|^2}{2}\, \beta_{ij} \dd\omega = c_{ij} \left(a_{ij}\, g\cdot v + \frac{a_{ij}^2}{2}|g|^2 \right).
	\end{equation*}
	Integrating against $f_i(v) f_j(v_*)$ and using \eqref{macro_quantities}, we have
	\begin{equation*}
		\int_{\R^d\times\R^d}  f_i f_{j*}\, g \dd v \dd v_* = n_i n_j (u_j - u_i), \quad \int_{\R^d\times\R^d}  f_i f_{j*}\, g\cdot v  \dd v \dd v_*= n_i n_j \Big( (u_j - u_i)\cdot u_i - d\frac{T_i}{m_i}\Big),
	\end{equation*}
	and 
    \begin{equation*}
    \int_{\R^d\times\R^d}  f_i f_{j*} |g|^2 \dd v \dd v_* = n_i n_j G_{ij}.
    \end{equation*}
    Multiplying by $m_i$ and recalling that $\kappa_{ij} = c_{ij} m_i a_{ij}$, we obtain \eqref{maxwell_momentum} and \eqref{maxwell_energy}, and \eqref{thermal_exchange} follows using conservation of mass. For $i=j$, we have $a_{ii}=(1+e_{ii})/2$, $G_{ii} = 2dT_i/m_i$, hence \eqref{maxwell_self}. Finally, $D_{ij}$ follows from \eqref{dissipation_functional}--\eqref{dissipation_rate}, using the same computation as above.
\end{proof}

\begin{remark}
	\label{remark_maxwell_stress}
	A similar computation gives the relaxation coefficient for the deviatoric stress and the heat flux. Let $P_i := \int_{\R^d} m_i (v-u_i)\otimes(v-u_i) f_i \dd v$, its traceless projection $P_i^\circ := P_i - \frac{1}{d}\mathrm{tr}(P_i) I$, and $q_i := \int_{\R^d} m_i \frac{|v-u_i|^2}{2} (v-u_i) f_i \dd v$. For the sake of notation, we will denote by $\circ$ the projection of the operator on the traceless subspace. For any $f_i$ with finite moments of order three,
	\begin{equation}
		\label{maxwell_relaxation}
		\begin{aligned}
		&\int_{\R^d} \Q_{i,i}(f_i,f_i)\, m_i \big((v-u_i)\otimes(v-u_i)\big)^\circ \dd v= -\lambda^{(2)}_{ii}\, n_i\, P_i^\circ, \\
		&\int_{\R^d} \Q_{i,i}(f_i,f_i)\, m_i \frac{|v-u_i|^2}{2} (v-u_i) \dd v = -\lambda^{(3)}_{ii}\, n_i\, q_i,
		\end{aligned}
	\end{equation}
	and
	\begin{equation}
		\label{maxwell_eigenvalues}
		\lambda^{(2)}_{ii} = c_{ii}\,(1+e_{ii}) \left( 1 - \frac{1+e_{ii}}{d+2}\right), \qquad \lambda^{(3)}_{ii} = c_{ii}\, a_{ii}\left(3 - a_{ii}\frac{d+8}{d+2}\right), \quad a_{ii}=\frac{1+e_{ii}}{2}.
	\end{equation}
	For elastic collisions, $\lambda^{(2)}_{ii} = \frac{2d}{d+2}c_{ii}$ and $\lambda^{(3)}_{ii} = \frac{2(d-1)}{d+2}c_{ii}$, and we recover the Prandtl number $\lambda^{(3)}_{ii}/\lambda^{(2)}_{ii} = (d-1)/d$, that is $2/3$ for $d=3$, in case of Maxwell molecules.
\end{remark}

\section{Equilibria and cooling process}
\label{Section_cooling}
This section is devoted to the analysis of the local equilibria of the systems, namely the states with vanishing energy dissipation. Following \cite{Mischler2006}, we will extend the investigation of cooling process to the case of inelastic mixtures.

\begin{lemma}
	\label{lemma_equilibria}
	Assume \eqref{kernel_general}--\eqref{generalized_hard_spheres}. Let $f_i, f_j$ be nonnegative measures on $\R^d$ with masses $n_i, n_j > 0$ and finite moments of order $2+\lambda$, such that $\E(\f)>0$. Let us also assume $e_{ij}<1$. Then $D_{ij}(f_i,f_j) = 0$ if and only if there exists $u\in\R^d$ such that
	\begin{equation*}
		f_i = n_i\, \delta_{v=u}, \qquad f_j = n_j\, \delta_{v=u}.
	\end{equation*}
	Moreover, for such $f_i,f_j$ we have $\Q_{i,j}(f_i,f_j)=0$ in the weak sense \eqref{weak_bispecies}, for any $e_{ij}\in[0,1]$. As a consequence, if $e_{ij}<1$ $\forall i,j$, then $\Q_i(\f)=0$ for all $i$ if and only if $f_i = n_i \delta_{v=u}$ for all $i$, with a common velocity $u \in \R^d$.
\end{lemma}

\begin{proof}
We follow the positivity argument of \cite[Proposition 5.1]{Mischler2006}. Let us recall that $D_{ij}$ is the energy dissipation functional \eqref{dissipation_functional} and $\Delta_{ij}$ is the energy dissipation rate \eqref{dissipation_rate}. In the $\sigma$-representation, by \eqref{kernel_general}, we have
\begin{equation*}
    \Delta_{ij}(u,\E) = \frac{\mu_{ij}}{4}(1-e_{ij}^2)\, |u|^{2+\lambda}\,\E^\gamma \int_{\Sph} (1-\langle \nu,\sigma\rangle)\, b_{ij}(\langle \nu,\sigma\rangle) \dd\sigma .
\end{equation*}
Since $1-\langle\nu,\sigma\rangle\geq 0$, $b_{ij}\geq\beta_1$ by \eqref{generalized_hard_spheres} and $\int_{\Sph}\langle\nu,\sigma\rangle\dd\sigma=0$, we can estimate
\begin{equation*}
	\Delta_{ij}(u,\E) \geq C_{ij}\, |u|^{2+\lambda}, \qquad C_{ij} := \frac{\mu_{ij}}{4}(1-e_{ij}^2)\, \beta_1\, |\Sph|\,\E^\gamma > 0.
\end{equation*}
We observe that $C_{ij}>0$, since $e_{ij}<1$ and $\E>0$. Therefore
\begin{equation*}
	0 = D_{ij}(f_i,f_j) \geq C_{ij} \int_{\R^d\times\R^d} |v-v_*|^{2+\lambda} \dd f_i(v) \dd f_j(v_*) \geq 0 ,
\end{equation*}
and the integral of $|v-v_*|^{2+\lambda}$ vanishes. By Hölder's inequality,
\begin{equation*}
	\int_{\R^d\times\R^d} |v-v_*|^{2} \dd f_i(v) \dd f_j(v_*) \leq (n_i n_j)^{\frac{\lambda}{2+\lambda}} \left( \int_{\R^d\times\R^d} |v-v_*|^{2+\lambda} \dd f_i(v) \dd f_j(v_*) \right)^{\frac{2}{2+\lambda}} = 0 .
\end{equation*}
On the other hand, expanding $|v-v_*|^2 = |v|^2 - 2\, v\cdot v_* + |v_*|^2$ and using \eqref{macro_quantities}, we have
\begin{multline*}
	\int_{\R^d\times\R^d} |v-v_*|^{2} \dd f_i(v) \dd f_j(v_*) = n_j \int_{\R^d} |v|^2 \dd f_i(v) - 2\, n_i n_j\, u_i\cdot u_j + n_i \int_{\R^d} |v_*|^2 \dd f_j(v_*) \\ = n_i n_j \left( |u_i-u_j|^2 + d\,\frac{T_i}{m_i} + d\,\frac{T_j}{m_j}\right).
\end{multline*}
	Hence $u_i=u_j=:u$ and $T_i=T_j=0$. Since $T_i=0$, for any $r>0$ we have
	\begin{equation*}
		f_i\big(\{|v-u|\geq r\}\big) \leq \frac{1}{r^2}\int_{\R^d}|v-u|^2 \dd f_i(v) = \frac{d\, T_i}{m_i\, r^2} = 0,
	\end{equation*}
	implying that $f_i$ must be concentrated at $v=u$, namely $f_i=n_i\delta_{v=u}$ by conservation of mass. The same computation holds for $f_j$.\\ 
    Conversely, let us suppose that 
    \begin{equation*}
        f_i = n_i\delta_{v=u} \qquad \text{and}  \qquad f_j=n_j\delta_{v=u},
    \end{equation*} 
    then 
    \begin{equation*}
    \int_{\R^d\times\R^d}  |v-v_*|^{2+\lambda}\dd f_i(v) \dd f_j(v_*) = 0,
    \end{equation*}
    hence $D_{ij}(f_i,f_j)=0$. Moreover, $v=v_*=u$ implies $v'=v$ by \eqref{omega_representation}, so that $\psi'-\psi=0$ in \eqref{weak_bispecies} and $\Q_{i,j}(f_i,f_j)=0$, independently of $e_{ij}$.
\end{proof}

\begin{remark}
	If we consider a mixture in which some of the collisions are elastic, then we expect a different behavior. For instance, if $e_{ii}<1$ and $e_{jj}=1$, then $\Q_{i,i}(f_i,f_i)=0$ forces $f_i$ to be a Dirac mass, while $\Q_{j,j}(f_j,f_j)=0$ forces $f_j$ to be a Maxwellian distribution \cite{cercignani1994}. This is the setting which will be investigated in Section~\ref{Section_elastic_inelastic}.
\end{remark}

We now consider the space homogeneous equation
\begin{equation}
	\label{homogeneous}
	\partial_t f_i = \Q_i(\f), \qquad i=1,\dots,M.
\end{equation}
Since the masses and the total momentum are conserved, we assume without loss of generality that the total momentum vanishes.

\begin{prop}[Cooling towards Dirac masses]\label{prop_cooling}
	Let $T_c \in (0,+\infty]$ be the time of life of a solution $\f$ to \eqref{homogeneous}, which conserves the mass of each species and has zero total momentum. Assume that $\E(t) := \E(\f(t)) \to 0$ when $t \to T_c$. Then, for each $i$,
	\begin{equation}
		\label{dirac_convergence}
		f_i(t,\cdot) \underset{t\to T_c}{\rightharpoonup} n_i\, \delta_{v=0} \quad \text{weakly-$*$ in } M^1(\R^d).
	\end{equation}
	Moreover, the following rate holds in the $1$-Wasserstein distance
	\begin{equation}
		\label{dirac_rate}
		W_1\!\left( \frac{f_i(t)}{n_i}, \delta_{v=0} \right) \leq \left( \frac{2\,\E(t)}{m_i\, n_i}\right)^{1/2}.
	\end{equation}
\end{prop}

\begin{proof}
	Following \cite[Proposition~5.1]{Mischler2006}, for any $0 \leq \varphi \in \mathcal{D}(\R^d\setminus\{0\})$, there exists $r>0$ such that $\varphi=0$ on $\mathcal{B}(0,r)$, and then there exists $C_\varphi = C_\varphi(r, \|\varphi\|_\infty)$ such that $|\varphi(v)| \leq C_\varphi |v|^2$. This implies that
	\begin{equation*}
		\int_{\R^d} m_i\, f_i\, \varphi \dd v \leq C_\varphi \int_{\R^d} m_i\, f_i\, |v|^2 \dd v \leq 2\, C_\varphi\, \E(t) \underset{t\to T_c}{\longrightarrow} 0,
	\end{equation*}
	from which we have that any weak-$*$ limit $\bar\mu_i$ of $f_i$ in $M^1(\R^d)$ satisfies $\mathrm{supp}\,\bar\mu_i \subset \{0\}$. Since the second moments of $f_i$ are bounded by $2\E(t)/m_i$, no mass is lost at infinity, since $\int_{|v|>R} f_i \dd v \leq \frac{2\E(0)}{m_i R^2}$ for all $t$. Hence any weak-$*$ limit has mass $n_i$ and is supported in $\{0\}$, and \eqref{dirac_convergence} follows. Finally, since the only coupling between a probability measure $\mu$ and $\delta_{v=0}$ is $\mu\otimes\delta_{v=0}$, we have $W_1(\mu,\delta_{v=0}) = \int_{\R^d}|v|\dd\mu(v)$, and the Cauchy--Schwarz inequality gives
	\begin{equation*}
		W_1\!\left( \frac{f_i}{n_i}, \delta_{v=0} \right) = \frac{1}{n_i}\int_{\R^d} |v|\, f_i \dd v \leq \left( \frac{1}{n_i} \int_{\R^d} |v|^2 f_i \dd v\right)^{1/2} \leq \left( \frac{2\,\E(t)}{m_i\, n_i}\right)^{1/2}. \qedhere
	\end{equation*}
\end{proof}

\begin{remark}
	For hard spheres and constant restitution coefficients, the energy satisfies Haff's law $$c(1+t)^{-2} \leq \E(t) \leq C (1+t)^{-2},$$ as shown in \cite{reytenna2024}, so that $T_c=+\infty$ and \eqref{dirac_convergence} gives the rate $\mathcal{O}((1+t)^{-1})$.  Proposition~\ref{prop_cooling} shows that the asymptotic states of the cooling process are the states with vanishing dissipation characterised in Lemma~\ref{lemma_equilibria}.
\end{remark}

\section{Hydrodynamic limit of fully inelastic mixtures}
\label{Section_fully_inelastic}
Let us consider the system \eqref{granular_gases} in the limit of small Knudsen number $\eps \ll 1$, namely for very frequent collisions, and assume that all the restitution coefficients satisfy $e_{ij} <1$. From now on, we take $\gamma=0$ in \eqref{kernel_general}, namely we consider mixtures of pseudo-Maxwellian molecules.\\
Let $\f^\eps$ be a family of solutions to \eqref{granular_gases}, and assume that $f^\eps_i \to f_i$ as $\eps \to 0$ formally. Multiplying \eqref{granular_gases} by $\eps$, we obtain $\Q_i(\f) = 0$ for all $i$. By Lemma~\ref{lemma_equilibria}, this means that the limit is monokinetic with a common velocity $u(t,x)$, i.e.
\begin{equation}
	\label{common_dirac}
	f_i(t,x,v) = n_i(t,x)\, \delta_{v = u(t,x)}, \qquad i=1,\dots,M.
\end{equation}
On the other hand, integrating \eqref{granular_gases} against $1$ for each species and against $m_i v$ and summing over $i$, using \eqref{conservation_mono}--\eqref{conservation_total}, we obtain 
\begin{equation*}
	\partial_t \rho_i^\eps + \nabla_x \cdot (\rho_i^\eps u_i^\eps) = 0, \qquad \partial_t \left( \sum_{i} \rho_i^\eps u_i^\eps \right) + \nabla_x \cdot \left( \sum_i \int_{\R^d} m_i\, v \otimes v\, f_i^\eps \dd v \right) = 0.
\end{equation*}
Using the monokinetic closure \eqref{common_dirac}, the momentum flux can be explicitly computed as  $\sum_i \int_{\R^d} m_i v \otimes v f_i \dd v = \rho\, u \otimes u$, and we obtain the multi-species pressureless Euler system
\begin{equation}
	\label{pressureless_limit}
	\begin{cases}
		\partial_t \rho_i + \nabla_x \cdot (\rho_i u)=0, \qquad i=1,\dots,M, \\[4pt]
		\partial_t(\rho u) + \nabla_x \cdot (\rho\, u \otimes u)=0.
	\end{cases}
\end{equation}
Since we are assuming common macroscopic velocity in the limit, in this regime the mixture behaves as a single pressureless gas. Moreover, \eqref{conservation_total} gives formally the entropy inequality
\begin{equation*}
	\partial_t \left( \frac{1}{2} \rho |u|^2 \right) + \nabla_x \cdot \left( \frac{1}{2} \rho |u|^2 u \right) \leq 0,
\end{equation*}
which is expected to select the physically relevant sticky-particles solutions, as in the single-species case \cite{Jabin2017}.

The great majority of the results in the literature for the pressureless Euler equations are concerned with the one-dimensional case \cite{Brenier1998, Bouchut1999a}. On the other hand, it is well known that the multi-dimensional pressureless Euler system is in general ill-posed, as shown in the $2$D setting by Bressan and Nguyen \cite{Bressan2014a}. Theoretical results recovering well-posedness in dimension $d \geq 2$ are very few. A recent paper of Bianchini and Daneri \cite{Bianchini2023} has shown that, for initial data in a suitable space of measures, generic solutions correspond to free flow, i.e. for a dense set of initial data particles never hit each other. 

\subsection{Multi-velocity regime}
	\label{remark_multivelocity}
	If cross-collisions are less frequent than self-collisions, namely considering the following scaling
    \begin{equation}
		\partial_t f_i^\eps + v \cdot \nabla_x f_i^\eps = \displaystyle \frac{1}{\eps} \Q_{i,i} (f_i^\eps,f_i^\eps) + \sum_{\substack{j=1\\j \neq i}}^M \Q_{i,j} (f_i^\eps,f_j^\eps),
    \end{equation}
    then only $\Q_{i,i}(f_i,f_i)=0$ is formally enforced in the limit, and $f_i = n_i\, \delta_{v=u_i}$ with possibly different velocities. In this case, the momentum of each species is not conserved, since we have exchange terms between species. Indeed, we obtain
	\begin{equation*}
		\begin{cases}
			\partial_t \rho_i + \nabla_x \cdot (\rho_i u_i)=0, \\[4pt]
			\partial_t(\rho_i u_i) + \nabla_x \cdot (\rho_i\, u_i \otimes u_i)= \displaystyle \sum_{j \neq i} \kappa_{ij}\, n_i n_j\, (u_j - u_i), \qquad i=1,\dots,M,
		\end{cases}
	\end{equation*}
	with $\kappa_{ij}$ defined in \eqref{maxwell_kernel}. This is a multi-species pressureless Euler system with nonlinear friction. Related multi-species pressureless systems with damping and nonlocal interactions have been studied in \cite{DiFrancesco2023}, and a similar system has been formally obtained as the hydrodynamic limit of a kinetic model for myxobacteria in \cite{Hittmeir2021}.


\section{Elastic--inelastic mixtures}
\label{Section_elastic_inelastic}
We now consider a binary mixture ($M=2$) in which species $1$ is a granular phase, undergoing inelastic self-collisions, and species $2$ is an ideal gas, undergoing elastic self-collisions. 
\begin{equation}
	\label{restitution_coefficients}
	e_{11} <1, \qquad e_{22}=1, \qquad e_{12}=e_{21}\in[0,1].
\end{equation}
This provides a kinetic description of particles dispersed in a gas, in which the gas relaxes towards Maxwellian distributions, while the granular particles relax towards Dirac masses. Throughout this section, we consider the following assumption.
\begin{hyp}
	All the kernels $\tilde B_{11}$, $\tilde B_{22}$ and $\tilde B_{12}=\tilde B_{21}$ are isotropic pseudo-Maxwellian kernels in the sense of \eqref{maxwell_kernel}, with constants $c_{11}, c_{22}, c_{12}>0$.
\end{hyp}
To simplify the notation, we define
\begin{multline*}
	w := u_1 - u_2, \quad \kappa := \kappa_{12}, \\ a := a_{21} = (1+e_{12})\frac{m_1}{m_1+m_2}, \quad \bar a := a_{12} = (1+e_{12}) \frac{m_2}{m_1+m_2},
\end{multline*}
and denote by $$\Max_{n,u,T}(v) := n \left( \frac{m_2}{2\pi T}\right)^{d/2} \exp\left( -\frac{m_2|v-u|^2}{2T}\right)$$ the Maxwellian distribution of the gas.

\subsection{The compressible regime}
\label{Section_compressible}
We first consider the hyperbolic scaling in which self-collisions are dominant, while cross-collisions are of order one, namely
\begin{equation}
	\label{scaling_compressible}
	\begin{cases}
		\partial_t f^\eps_1 + v \cdot \nabla_x f^\eps_1 = \displaystyle \frac{1}{\eps} \Q_{1,1} (f^\eps_1,f^\eps_1) + \Q_{1,2}(f^\eps_1, f^\eps_2),\\[10pt]
		\partial_t f^\eps_2 + v \cdot \nabla_x f^\eps_2 = \displaystyle \Q_{2,1} (f^\eps_2,f^\eps_1) + \frac{1}{\eps} \Q_{2,2}(f^\eps_2, f^\eps_2) .
	\end{cases}
\end{equation}

To avoid the singularity in the right-hand side of \eqref{scaling_compressible} as $\eps \to 0$, we formally require the self-collision operators to vanish, namely
\begin{equation*}
	\Q_{1,1} (f_1, f_1)=0, \qquad \Q_{2,2} (f_2, f_2)=0.
\end{equation*}
By Lemma~\ref{lemma_equilibria} and \cite{cercignani1994}, these conditions enforce the limits
\begin{equation}
	\label{local_equilibria_compressible}
	f_1 = n_1\, \delta_{v=u_1}, \qquad f_2 = \Max_{n_2,u_2,T_2},
\end{equation}
with two different macroscopic velocities $u_1$ and $u_2$. The conserved quantities are $n_1$, $m_1 v$ for the granular phase and $n_2$, $m_2 v$, $m_2|v|^2/2$ for the elastic gas. Taking the corresponding moments of \eqref{scaling_compressible} and passing formally to the limit $\eps\to 0$, using the conservation properties \eqref{conservation_mono}, applying Lemma~\ref{lemma_maxwell_moments} with $T_1=0$, and substituting the closures
\begin{gather*}
	\int_{\R^d} m_1\, v \otimes v\, f_1 \dd v = \rho_1 u_1 \otimes u_1, \qquad \int_{\R^d} m_2\, v \otimes v\, f_2 \dd v = \rho_2 u_2 \otimes u_2 + n_2 T_2\, I, \\
	\int_{\R^d} m_2\frac{|v|^2}{2} v f_2 \dd v = (E_2 + n_2T_2) u_2,
\end{gather*}
where $E_2 := \frac{1}{2}\rho_2|u_2|^2 + \frac{d}{2}n_2 T_2$, we obtain the following pressureless Euler--compressible Euler system
\begin{equation}
	\label{limit_compressible_euler}
	\begin{cases}
		\partial_t \rho_1 + \nabla_x \cdot (\rho_1 u_1) = 0,\\[4pt]
		\partial_t (\rho_1 u_1) + \nabla_x \cdot (\rho_1 u_1 \otimes u_1) = -\kappa\, n_1 n_2\, w,\\[4pt]
		\partial_t \rho_2 + \nabla_x \cdot(\rho_2 u_2) = 0,\\[4pt]
		\partial_t (\rho_2 u_2) + \nabla_x \cdot (\rho_2 u_2 \otimes u_2) + \nabla_x (n_2 T_2) = \kappa\, n_1 n_2\, w,\\[4pt]
		\partial_t E_2 + \nabla_x \cdot \big( (E_2 + n_2 T_2) u_2 \big) = \kappa\, n_1 n_2\, w \cdot u_2 \\[4pt]
		\hspace{5cm} + c_{12}\, a\, n_1 n_2 \left( \dfrac{m_2 a}{2} |w|^2 - d\, T_2 \left(1-\dfrac{a}{2}\right) \right).
	\end{cases}
\end{equation}
where we recall that $w = u_1 - u_2$ is the relative velocity between the two phases.
The two phases are coupled through a drag force $\kappa n_1 n_2 w$, depending on the relative velocity and a source term in the gas energy equation. We observe that the kinetic energy of the gas is dissipated even when cross-collisions are elastic, i.e. $e_{12}=1$, since
\begin{multline}
    \label{energy_identity_compressible}
    \frac{\dd}{\dd t} \int_{\mathbb{T}^d} \left( \frac{1}{2}\rho_1 |u_1|^2 + E_2 \right) \dd x \\ = - c_{12}\, a \left(1 - \frac{a}{2}\right)\int_{\mathbb{T}^d} n_1 n_2 \left( m_2 |w|^2 + d\, T_2\right) \dd x \leq 0,
\end{multline}
where $1 - \frac{a}{2} = \frac{2m_2 + (1-e_{12}) m_1}{2(m_1+m_2)}>0$. 

\begin{remark}
    The dissipation in \eqref{energy_identity_compressible} is the sum of cross-collision dissipation $D_{12}$ and the thermal exchange between the two phases, defined as
    \begin{equation*}
        \Theta_{12} = \frac{1}{2} c_{12}\, m_1 \bar a^2 n_1 n_2 \Big(|w|^2 + d \frac{T_2}{m_2}\Big)>0.
    \end{equation*}
    This term corresponds to the energy transferred from granular particles, which is dissipated in the limit $\eps \to 0$. As a result, the granular gas acts as a ``thermal sink'', cooling the elastic gas even when cross-collisions are elastic.
\end{remark}

\begin{remark}[Heavy grains]
	\label{remark_heavy_grains}
	In the limit of heavy grains $m_2/m_1 \to 0$, we have $a \to 1+e_{12}$ and $1-a/2 \to (1-e_{12})/2$. Therefore, if gas--grain collisions are elastic, the energy sink in \eqref{limit_compressible_euler} vanishes, while the friction coefficient $\kappa \to c_{12}(1+e_{12})\,m_2$ remains of order one. This property enables the derivation of the hydrodynamic limit in the incompressible regime below.
\end{remark}
 
\subsection{The incompressible regime}
\label{Section_incompressible}
We now derive an incompressible Navier--Stokes--Fourier system for the gas. Following Bardos, Golse and Levermore \cite{bardos1991}, we require the gas to remain close to a global Maxwellian, with fluctuations of order $\eps$ and we consider a  diffusive scaling.\\
To maintain a drag force of order one, without affecting the thermal stability of the gas, we must properly choose the scaling. The granular paticles move with velocities of order $\eps$, and the mass densities of the two species must be comparable. Since the energy sink $-c_{12}\,a\,(1-a/2)\, d\, n_1 n_2 T_2$ acts on the temperature of the gas, to preserve the incompressible regime we require this term to be negligible. By Remark~\ref{remark_heavy_grains}, this is achieved assuming heavy grains and elastic cross collisions.\\
Following \cite{Bernard2017}, we adopt the following scaling
\begin{equation}
	\label{parameters_incompressible}
	m_2 = 1, \qquad m_1 = \eps^{-2}, \qquad e_{12} = 1, \qquad n_1 = O(\eps^2), \qquad e_{11}<1,
\end{equation}
which yields the scaled system
\begin{equation}
	\label{scaling_incompressible}
	\begin{cases}
		\eps\, \partial_t f^\eps_1 + v \cdot \nabla_x f^\eps_1 = \displaystyle \frac{1}{\eps^{\alpha}} \Q_{1,1} (f^\eps_1,f^\eps_1) + \frac{1}{\eps}\Q_{1,2}(f^\eps_1, f^\eps_2),\\[10pt]
		\eps\, \partial_t f^\eps_2 + v \cdot \nabla_x f^\eps_2 = \displaystyle \frac{1}{\eps} \Q_{2,2}(f^\eps_2, f^\eps_2) + \frac{1}{\eps}\Q_{2,1} (f^\eps_2,f^\eps_1),
	\end{cases}
	\qquad \alpha > 1.
\end{equation}
We also assume well-prepared initial data
\begin{equation}
	\label{ansatz_incompressible}
	f^\eps_2 = \Max_{1,0,1}\,(1 + \eps\, g^\eps), \qquad \int_{\R^d} f_1^\eps \dd v = \eps^2 \varrho^\eps, \qquad \int_{\R^d} v f^\eps_1 \dd v = \eps^3\, \varrho^\eps u_1^\eps,
\end{equation}
where $\varrho^\eps$ and $\eps u_1^\eps$ represent the mass density and velocity of the granular particles, respectively.
 
\subsubsection{Grain temperature limit}
By Lemma~\ref{lemma_maxwell_moments}, the thermal exchange between gas and grains is $$\Theta_{12} = 2\, d\, c_{12}\, \eps^4 \varrho^\eps\, (1 - T_1^\eps) + O(\eps^5).$$ 
However, inelastic self-collisions dissipate energy at a rate proportional to $\eps^{-\alpha}$. Since $\alpha>1$ the dissipation dominates, and the grain temperature vanishes
\begin{equation*}
	T_1 = \frac{8\, c_{12}}{c_{11}(1-e_{11}^2)\, \varrho}\, \eps^{\alpha-1} + o(\eps^{\alpha -1}) \xrightarrow[\eps\to0]{} 0.
\end{equation*}
Since the kinetic energy remains of order one, the granular phase becomes monokinetic, $f_1 \simeq \eps^2 \varrho^\eps\, \delta_{v = \eps u_1^\eps}$, and its internal pressure negligible with respect to the momentum flux $\eps^2 \varrho^\eps u_1^\eps\otimes u_1^\eps$.
 
\subsubsection{Limit system}
Taking moments of \eqref{scaling_incompressible} for the granular phase yields
\begin{align*}
	&\eps^3 \left[ \partial_t \varrho^\eps + \nabla_x \cdot (\varrho^\eps u_1^\eps) \right] = 0, \\ &\eps^2 \left[ \partial_t(\varrho u_1^\eps) + \nabla_x \cdot (\varrho u_1^\eps\otimes u_1^\eps)\right] + \nabla_x\cdot P_1^\eps = -\eps^2 \bar\kappa\, n_2^\eps\, \varrho^\eps\, (u_1^\eps - u_2^\eps),
\end{align*}
where 
\begin{equation*}
    \eps u_2^\eps := \int_{\R^d} v f_2^\eps \dd v, \qquad \bar\kappa := \lim_{\eps\to0} \kappa_{12}/m_2 = 2c_{12}.
\end{equation*} 

For the gas phase, the effective collision frequency with the granular particles is $\mathcal{O}(\eps)$. Hence, the cross-collision operator only contributes at order $\eps^2$ in the equation for $g^\eps$, meaning the gas viscosity and the heat conductivity remain unchanged. The phases couple through a drag force $\eps^2\bar\kappa\varrho(u_1 - u_2)$, while the energy exchange is negligible $O(\eps^3)$.\\
Following the classical moment method of Bardos, Golse and Levermore \cite{bardos1991}, $g^\eps$ converges formally to a Maxwellian $g = \tilde\rho + u_2\cdot v + \theta\frac{|v|^2-d}{2}$ and $(\varrho^\eps, u_1^\eps, u_2^\eps) \to (\varrho, u_1, u_2)$. Thus, we obtain the pressureless Euler--incompressible Navier--Stokes--Fourier system
\begin{equation}
	\label{limit_incompressible}
	\begin{cases}
		\partial_t \varrho + \nabla_x \cdot (\varrho u_1) = 0,\\[4pt]
		\partial_t (\varrho u_1) + \nabla_x \cdot (\varrho u_1 \otimes u_1) = -\bar\kappa\, \varrho\, (u_1-u_2),\\[4pt]
		\partial_t u_2 + \nabla_x\cdot(u_2 \otimes u_2) + \nabla_x \pi - \nu\, \Delta_x u_2 = \bar\kappa\, \varrho\, (u_1-u_2), \qquad \nabla_x \cdot u_2 = 0,\\[4pt]
		\partial_t \theta + u_2 \cdot \nabla_x \theta - \frac{2}{d+2}\, k\, \Delta_x \theta = 0, \qquad \nabla_x (\tilde\rho + \theta) = 0,
	\end{cases}
\end{equation}
where $\pi$ is the pressure, $\nu$ and $k$ are the viscosity and the heat conductivity of the gas, respectively. For Maxwell molecules, a classical Chapman--Enskog expansion \cite[Section~5.2]{golse2005}, together with Remark~\ref{remark_maxwell_stress}, gives for $T_2=m_2=1$
\begin{equation*}
	\nu = \frac{1}{\lambda^{(2)}_{22}} = \frac{d+2}{2d\, c_{22}}, \qquad k = \frac{d+2}{2\,\lambda^{(3)}_{22}} = \frac{(d+2)^2}{4(d-1)\,c_{22}},
\end{equation*}
recalling the definition of $c_{ii}$ given in Eq.~\eqref{eq:def_cii}.
The limit system \eqref{limit_incompressible} consists in a pressureless Euler system coupled with an incompressible Navier--Stokes system through the drag force, where the gas temperature is passively transported and diffused. Using the normalisation $\bar\kappa = \nu = 1$, these equations are the pressureless Euler--Navier--Stokes system studied by Choi and coauthors \cite{Choi2021, Choi2023, Choi2024}.
 
\begin{remark}
	If gas--grain collisions are nearly elastic, $1-e_{12} = r\eps$ with $r>0$, then the energy sink becomes of order $\eps^2$, introducing an additional cooling term proportional to $r\varrho$ into the temperature equation, in the spirit of the modified Navier--Stokes--Fourier system of \cite{alonsolodstristani2022}. If instead $1-e_{12}$ is of order one, the gas cools on a time scale which is too short for the incompressible regime.
\end{remark}

\subsection*{Declaration on the use of generative AI}
During the preparation of this work the author used a generative AI tool (Claude Opus 5.5, Anthropic) to check the proofs and computations, to suggest the computation of the relaxation rates in Remark~\ref{remark_maxwell_stress}, to improve the language and readability of the manuscript. After using this tool, the author reviewed and edited the content as needed and takes full responsibility for the content of the publication.

\subsection*{Data Availability} Data sharing not applicable to this article as no datasets were generated or analysed during the current study.

\subsection*{Conflict of interest} No conflict of interest is extant in the present work.

\section*{Acknowledgement}
The author acknowledges the help of Andrea Bondesan and Thomas Rey, who read and usefully commented the draft of this manuscript.\\
The author received funding from the European Union's Horizon Europe research and innovation program under the Marie Skłodowska-Curie Doctoral Network DataHyking (Grant No. 101072546). The author is member of the INdAM Research National Group of Scientific Computing (INdAM-GNCS).\\

\bibliography{References}
\bibliographystyle{acm}

\end{document}